\documentclass[12pt]{amsart}  	

\usepackage[margin=1in]{geometry}  

\usepackage[all]{xy}						
\usepackage{amssymb}
\usepackage{amscd,latexsym,amsthm,amsfonts,amssymb,amsmath,amsxtra}

\usepackage[colorlinks]{hyperref}
\usepackage{mathtools}
\usepackage{tabularx}
\usepackage{tikz-cd}
\usepackage{tensor}
\usepackage{newpxtext}
\usepackage{newpxmath}

\usepackage{chngcntr}
\numberwithin{equation}{section}
\newcounter{keepeqno}

\hypersetup{linkcolor=black, citecolor=black}

\newcommand{\BA}{{\mathbb {A}}}

\newcommand{\BC}{{\mathbb {C}}}

\newcommand{\BG}{{\mathbb {G}}}

\newcommand{\BL}{{\mathbb {L}}}

\newcommand{\BR}{{\mathbb {R}}}
\newcommand{\BS}{{\mathbb {S}}}

\newcommand{\BW}{{\mathbb {W}}}

\newcommand{\BZ}{{\mathbb {Z}}}

\newcommand{\CC}{{\mathcal {C}}}

\newcommand{\CF}{{\mathcal {F}}}

\newcommand{\CH}{{\mathcal {H}}}

\newcommand{\CL}{{\mathcal {L}}}
\newcommand{\CM}{{\mathcal {M}}}

\newcommand{\CS}{{\mathcal {S}}}
\newcommand{\CT}{{\mathcal {T}}}

\newcommand{\FS}{{\mathfrak {S}}}

\newcommand{\Fg}{{\mathfrak {g}}}

\newcommand{\Fl}{{\mathfrak {l}}}

\newcommand{\Fo}{{\mathfrak {o}}}

\newcommand{\RB}{{\mathrm {B}}}

\newcommand{\RD}{{\mathrm {D}}}
\newcommand{\RE}{{\mathrm {E}}}
\newcommand{\RF}{{\mathrm {F}}}
\newcommand{\RG}{{\mathrm {G}}}
\newcommand{\RH}{{\mathrm {H}}}
\newcommand{\RI}{{\mathrm {I}}}

\newcommand{\RK}{{\mathrm {K}}}

\newcommand{\RM}{{\mathrm {M}}}
\newcommand{\RN}{{\mathrm {N}}}
\newcommand{\RO}{{\mathrm {O}}}
\newcommand{\RP}{{\mathrm {P}}}

\newcommand{\RT}{{\mathrm {T}}}

\newcommand{\RX}{{\mathrm {X}}}
\newcommand{\RY}{{\mathrm {Y}}}

\newcommand{\Sat}{{\mathrm {Sat}}}

\newcommand{\disc}{{\mathrm{disc}}}

\newcommand{\GL}{{\mathrm{GL}}}
\newcommand{\Gr}{{\mathrm{Gr}}}

\newcommand{\Hom}{{\mathrm{Hom}}}

\renewcommand{\Im}{{\mathrm{Im}}}

\newcommand{\Mat}{{\mathrm{Mat}}}

\newcommand{\PGL}{{\mathrm{PGL}}}

\renewcommand{\Re}{{\mathrm{Re}}}

\newcommand{\Res}{{\mathrm{Res}}}

\newcommand{\SL}{{\mathrm{SL}}}

\newcommand{\Spec}{{\mathrm{Spec}}}

\newcommand{\Sym}{{\mathrm{Sym}}}

\newcommand{\tr}{{\mathrm{tr}}}

\newcommand{\ud}{\,\mathrm{d}}
\newcommand{\vol}{{\mathrm{vol}}}

\def\diag{{\rm diag}}

\def\val{\mathrm{val}}
\newcommand{\sslash}{\mathbin{/\mkern-6mu/}}

\newcommand{\quash}[1]{}  

\newtheorem{thm}{Theorem}[section]
\newtheorem{dfn}[thm]{Definition}
\newtheorem{rmk}[thm]{Remark}
\newtheorem{exm}[thm]{Example}
\newtheorem{prp}[thm]{Proposition}
\newtheorem{lem}[thm]{Lemma}

\makeatletter

\newcommand{\Rmnum}[1]{\expandafter\@slowromancap\romannumeral #1@}
\makeatother

\begin{document}

    \title[]{The Unramified Plancherel Formula for $\RO_n\backslash\GL_n$}

    \date{\today}
    
    \author{Tsao-Hsien Chen}
    
    \address{School of Mathematics, University of Minnesota, 451 Vincent Hall,
206 Church St. S.E., Minneapolis, Minnsota 55455\\USA.}     \email{chenth@umn.edu}
    
    \author{Zhaolin Li}
    \address{Department of Mathematics, Johns Hopkins University, 404 Krieger Hall, 3400 N. Charles Street, Baltimore, Maryland 21218\\ USA.}
   \email{zli468@jh.edu}
    \subjclass[2010]{}
    \date{\today}

\begin{abstract}
Let $\RX=\RO_n\backslash\GL_n$ be the space of non-degenerate symmetric $n\times n$ matrices over a non-Archimedean local field of odd residual characteristic. We compute the unramified Plancherel formula for $\RX$ in terms of the $L$-value associated with the variety $\RM^\vee=\RY\times\RY$, where $\RY$ is the variety of square-zero $n\times n$ matrices.
Along the way, we establish a connection with the symplectic resolution of $\RY$ and predictions for the Hamiltonian dual of $\RT^{*}\RX$.
\end{abstract}

   \maketitle
 \tableofcontents

\section{Introduction}
Let $\RX=\RO_n\backslash\GL_n$ be the space of non-degenerate symmetric $n\times n$ matrices over a non-Archimedean local field $F$ of odd residual characteristic. The goal of this paper is to establish an unramified Plancherel formula for $\RX(F)$, generalizing the formula for $n=2$ established in \cite[Theorem 4 in \S 2]{Hir89}.

To state our main result, consider the space $\CL^2(\RX(F))$ of square-integrable functions on $\RX(F)$. Let $\BL_{\RX}=1_{\RX(\Fo_{\RF})}\in\CL^2(\RX(F))$ be the basic function, that is, the characteristic function of $\RX(\Fo_{\RF})$, where $\Fo_{\RF}\subset F$ is the ring of integers.

Let $\RY=\{N\in\Mat_n(\BC)\mid N^2=0\}$ be the variety of square-zero $n\times n$ complex matrices, and set
\[
\RM^\vee=\RY\times\RY,
\]
viewed as a $\GL_n(\mathbb C)$-variety under the diagonal conjugation action. Following \cite{CV26}, we consider the local $L$-value
\[
L(z,\RM^\vee,s)=L(z,\RY,s)^2
\]
associated with $\RM^\vee$, as defined in~\eqref{L-vallue}.

\begin{thm}\label{intro:thm_pl}
For any element $h\in\CH(\GL_n,\RK)$ of the spherical Hecke algebra of $\GL_n$, we have
\[
\langle h\star \BL_{\RX},\BL_{\RX}\rangle_{\CL^2(\RX(F))}=\int_{\BS^n} \Sat(h)(z) \frac{L(z,\RM^{\vee},1)}{L(z,\Fg\Fl_n,1)}\ud\mu_{\GL_n}(z),
 \]
where $\Sat(h)$ denotes the Satake transform of $h$ and $\ud\mu_{\GL_n}$ is the Plancherel measure for $\GL_n$, given by
\[
\ud \mu_{\GL_n}(z)=\frac{\prod_{j=1}^{n}(1-q^{-j})}{n!(1-q^{-1})^{n}}\prod_{1\le i<j\le n}
\left|\frac{1-\frac{z_i}{z_j}}{1-q^{-1}\frac{z_i}{z_j}}\right|^{2} d^{\times}z.
\]
Here $\ud^{\times}z$ denotes the normalized Haar measure on the maximal compact subgroup $\BS^n$ of the diagonal torus of $\GL_n(\mathbb C)$.
\end{thm}

The theorem is restated as Theorem \ref{thm_pl}. We refer to Section \ref{sec_pl} for a more detailed explanation of its statement.

 We observe that Hironaka's spherical transform can be expressed in terms of the relative Satake transforms for $\RX$ developed in \cite{Sak08} and Mellin transforms, and then identify the inner product with an integral against the local $L$-value associated with $\RM^\vee$. A novel ingredient in this last identification is the use of the symplectic resolution
\[
\mu:\RT^*\Gr\left(\lfloor\frac{n}{2}\rfloor,n\right)\longrightarrow\RY
\]
of the variety $\RY$ of square-zero matrices; see the proof of Proposition \ref{prp_dualL}.

The formulation of the Plancherel formula for $\RX$ in terms of the variety $\RM^\vee$, as in Theorem \ref{intro:thm_pl}, is inspired by the notion of Hamiltonian dual varieties in the framework of relative Langlands duality developed in \cite{BZSV24}. Note that $X=\RO_n\backslash\GL_n$ is a spherical variety with spherical roots of type $\RN$ and is therefore excluded from the discussion in \emph{loc. cit.} Nevertheless, our result leads us to predict that $\RM^\vee$ is the Hamiltonian dual variety of $\RT^*\RX$. To our knowledge, $\RX=\RO_n\backslash\GL_n$ provides the first family of spherical varieties with spherical roots of type $\RN$ for which the unramified Plancherel formula yields a prediction for the dual Hamiltonian variety.
This work is also motivated by Jacquet's conjecture on orthogonal periods and covering groups \cite{Jac91} and its connections with quantum groups explored in \cite{MJ24,BP25}. 
We plan to investigate these connections further in forthcoming joint work with Mark Macerato.

\subsection{The Organization of the Paper}
In Section~\ref{sec_sat}, following \cite{Sak08}, we establish the relative Satake transform for $X=\RO_n\backslash\GL_n$ and identify it with the spherical transform introduced by Hironaka in \cite{Hir88}. In Section~\ref{sec_pl}, we state and prove the unramified Plancherel formula for $\RX$ in terms of the local $L$-values associated with the variety $\RM^\vee$.
\subsection{Acknowledgements}

We thank Solomon Friedberg, Dihua Jiang, Spencer Leslie, Mark Macerato, Omer Offen, Yiannis Sakellaridis, Murilo Corato Zanarella, Jiandi Zou, and Xin Zou for helpful discussions. The second author also acknowledges the contribution of an AI assistant, which, over the course of several exchanges, provided the inductive argument used in the proof of Proposition~\ref{prp_comparison}.

The research of T.-H.~Chen is supported by NSF grant DMS-2143722 and a Simons Fellowship in Mathematics.

\section{Relative Satake Transforms}\label{sec_sat}

Let us start with the classical Satake transforms to fix our notations. For the purpose of this paper, let $\RG$ be a split reductive group over $\RF$ with fixed Borel pairs $(\RB,\RT)$. Let $\RG^\vee$ be the dual group with the corresponding Borel pair $(\RB^\vee,\RT^\vee)$. Let $X^*(\RT)$ be the $\RF$-rational characters of $\RT$ and $X_*(\RT)$ be the $\RF$-rational co-characters of $\RT$. Then $X^*(\RT)=X_*(\RT^\vee)$ and $X^*(\RT^\vee)=X_*(\RT)$. We denote by $X^{*}(\RT)^+$ and $X_{*}(\RT)^+$, respectively, the dominant cones in $X^*(\RT)$ and $X_*(\RT)$, respectively, with the positivity being associated to the chosen Borel subgroup. We denote by $\Delta$ the set of simple roots and $\Delta^{\vee}$ the set of simple coroots, respectively. In this way, we obtain the 
based root datum $(X^*(\RT),\Delta,X_*(\RT),\Delta^\vee)$ of $\RG$ with respect to $(\RB,\RT)$ and the based root datum $(X_{*}(\RT),\Delta^{\vee},X^{*}(\RT),\Delta)$ of $\RG^\vee$ with respect to $(\RB^{\vee},\RT^{\vee})$. 

Fix a hyperspecial vertex in the Bruhat-Tits building of $\RG$ that lies in the apartment determined by $\RT$. It determines a hyperspecial maximal open compact subgroup $\RK$ of $\RG$. Note that $\RK_{\RT}:=\RT(\RF)\cap \RK$ is a hyperspecial subgroup of $\RT$. Let $\RT^+$ be the image of $X_{*}(\RT)^+$ under the map $\mu\mapsto \mu(\varpi_{\RF})$. We have the Cartan decomposition 
\[
\RG(\RF)=\RK \RT^+\RK.
\]
We take the Haar measure on $\RG(\RF)$ such that the volume of $\RK$ is $1$. The spherical Hecke algebra of $\CH(\RG,\RK)$ is defined as the 
convolution algebra of compactly supported $\RK$-bi-invariant $\BC$-valued functions on $\RG(\RF)$. The same definition applies to $\RT$ 
with respect to $\RK_{\RT}$ and the Weyl group $\BW_{\RG}$ acts on $\CH(\RT,\RK_{\RT})$.

The Satake isomorphism, as is defined in \cite{Sat63} yields an isomorphism of algebras:
\begin{align}\label{Sat}
   \CH(\RG,\RK)\rightarrow \CH(\RT,\RK_{\RT})^{\BW_{\RG}},\quad h \mapsto \left( t \mapsto \delta_{\RB}^{\frac{1}{2}}(t)\int_{\RN} h(tn)\ud n \right),
\end{align}
where $\delta_{\RB}$ is the modular character on $\RB$ and $\ud n$ is the Haar measure on $\RN$ such that the volume of $\RN\cap \RK$ is $1$. 

Note that $X_{*}(\RT)\cong \RT/\RK_{\RT}\colon\mu\mapsto \mu(\varpi_{\RF})$, which implies that 
\[
\CH(\RT,\RK_{\RT})^{\BW_{\RG}}\cong \BC[X_{*}(\RT)]^{\BW_{\RG}}=\BC[X^{*}(\RT^{\vee})]^{\BW_{\RG}}.
\]
Write \[\Sat:\CH(\RG,\RK)\rightarrow\CH(\RT,\RK_{\RT})^{\BW_{\RG}}\rightarrow\BC[X^*(\RT^{\vee})]^{\BW_{\RG}}.\]

\begin{rmk}
    The Satake transform can be extended to the space of Harish-Chandra Schwartz functions by \cite[\S III.6]{Wal03} on the maximal compact subgroup $\Hom(X_*(\RT),\BS^1)$ of the dual torus $\RT^{\vee}(\BC)$.
\end{rmk}

\begin{exm}\label{ex_sat}
    For $\RG=\GL_n$, take $\RB$ to be the Borel subgroup consisting of upper triangular matrices, $\RT$ to be the maximal torus consisting of diagonal matrices, and $\RK:=\GL_n(\Fo_{\RF})$. An unramfied character $\chi$ of the $\RT$ is of the form
    \[
\chi(\diag(\varpi_{\RF}^{\mu_1},\cdots,\varpi^{\mu_n}))=z_1^{\mu_1}\cdots z_n^{\mu_n}
    \]
    for any $\mu:=(\mu_1,\cdots,\mu_n)\in\BZ^n$, with $(z_1,\cdots,z_n)\in(\BC^{\times})^n$. Then the Satake transform of $\GL_n$ is 
    \[
    \Sat(h)(z_1,\cdots,z_n)=\sum_{\mu\in\BZ^n}q^{-\frac{1}{2}\sum_{i<j}(\mu_i-\mu_j)}\cdot \int_{\RN}h(\diag(\varpi_1^{\mu_{\RF}},\cdots\varpi_{\RF} ^{\mu_n})n)\ud n\cdot z_1^{\mu_1}\cdots z_n^{\mu_n}
    \]
    for $h\in\CH(\RG,\RK)$.
\end{exm}

Our treatment of the relative Satake transform follows the approach introduced by Y. Sakellaridis~\cite{Sak08}. For simplicity, we briefly describe the construction in the setting of strongly tempered case considered by Y. Sakellaridis and J. Wang~\cite{SW22}. Let $\RX$ be a strongly tempered spherical variety, then we have the Radon transform, which is the push-forward from Schwartz measures on $\RX(\RF)$ to $\RX\sslash\RN(\RF)$ through the canonical map $\RX\rightarrow\RX\sslash\RN$, which can be viewed as measures on $\RT(\RF)$ through the action on a fixed base point $x_0$ in the open $\RB$-orbit $\RX^{\circ}\subset\RX$, followed by a Mellin transform on $\RT(\RF)$. 

Now let us describe the relative Satake transform explicitly for the case $\RX=\RO_n\backslash\GL_n$. Let us identify $\RX$ with the variety of non-degenerate symmetric matrices of size $n$, and the action of $\GL_n$ is given by
\[
g.x:={^tg}xg,\;g\in\GL_n\;\mathrm{and}\;x\in\RX.
\]
For $x\in\RX$, write $d_i(x)$ for the determinant of the upper-left $i\times i$ block of $x$, for $1\leq i\leq n.$

\begin{prp}
   \begin{enumerate}
       \item $\RX/\sslash\RN=\Spec\;\RF[d_1,\cdots,d_{n-1},d_n^{\pm}]$.
       \item Let $\RX^{\circ}:=\{x\in\RX\mid d_i(x)\neq 0\;\forall 1\leq i\leq n\}$. Then $\RX^{\circ}$ is the open $\RB$-orbit in $\RX$.
   \end{enumerate}
\end{prp}

\begin{proof}
    $(1)$ is from \cite[Theorem 5.7.3]{GW09}. As for $(2)$, it is well-known that there is unique decomposition $x=LDU$, where $L$ is lower triangular with diagonal entries $1$, $D$ is diagonal and $U$ is upper triangular with diagonal entries $1$. As $x$ is symmetric, the uniqueness tells us that $L=U$, hence we have $x=D^{\frac{1}{2}}U.\RI_n$ over $\overline{\RF}$, where $D^{\frac{1}{2}}$ is the diagonal matrix obtained by taking square roots of each entry in $D$.
\end{proof}

\begin{dfn}
Let $f\in\CC_{c}^{\infty}(\RX(\RF))^{\RK}$, and $t=\diag(t_1,\cdots,t_n)\in\RT(\RF)$, the relative Satake transform is defined by
\[
\CT f(t):=\prod_{1\leq i< j\leq n}\left| \frac{t_i}{t_j} \right|^{\frac{1}{4}}\int_{\RN(\RF)}f\left(  {^tn}tn \right)\ud n,
\] 
where $\ud n$ is the Haar masure such that $\vol(\RN(\Fo_{\RF}),\ud n)=1$.
\end{dfn}

Note that $f$ is $\RK$-invariant, hence $\CT f$ is invariant under the action of $((\Fo_{\RF}^{\times})^2)^n\subset\RT(\RF)$, then we only need to take care of the Mellin transform with respect to unramified character $\chi$ of $\RT(\RF)$ that are trivial on $((\Fo_{\RF}^{\times})^2)^n\subset\RT(\RF)$.

\begin{dfn}
    For any unramified character $\chi$ of $\RT(\RF)$ such that $\chi \left( ((\Fo_{\RF}^{\times})^2)^n \right)  =1$, define the Mellin transform for $y=(y_1,\cdots,y_n)\in(\BC^{\times})^n$ as
\[
\CM_{\chi}(f)(y):=   (1-q^{-1})^n\int_{\RT(\RF)}\CT(f^{\vee})(t)\chi(t)\prod_{i=1}^n y_i^{\val t_i}\ud^{\times}t_i,
\]
where the Haar meausre is such that $\vol(\Fo_{\RF}^{\times},\ud^{\times}t_i)=1$, and $f^{\vee}(x):=f(x^{-1})$. 
\end{dfn}

\begin{rmk}
    We initially define the Mellin transform in the domain
\[
 \left|\frac{y_i}{y_{i+1}}\right|<q^{-1/2} \;\mathrm{for}\; 1\le i<n,
\]
and then by analytic continuation as in \cite{Igu78}. In the parameters of Example~\ref{ex_hir}, this is the condition $\Re(s_i)>0$ for $1\le i<n$, see \cite{Hir88}.
\end{rmk}

\begin{prp}
    For any $h\in\CH(\RG,\RK)$, we have
\[
\CM_{\chi}(h\star f)(y)=\Sat(h)(y_1^2,\cdots,y_n^2)\CM_{\chi}(f)(y),
\]
where 
\[
h\star f(x):=\int_{\RG(\RF)}h(g)f({^tg}xg)\ud g.
\]
\end{prp}

\begin{proof}
Let us first compute that
\begin{align*}
    \CT((h\star f)^{\vee})(t)&=\delta_{\RB}^{\frac{1}{4}}(t)\int_{\RN(\RF)} (h\star f)^{\vee}(  {^tn}t n  )\ud n\\
    &= \delta_{\RB}^{\frac{1}{4}}(t)\int_{\RN}\int_{\RG} h(g)f( ({^t g}) n^{-1} t^{-1} ({^tn^{-1}}) g   )\ud g\ud n\\
    &=\int_{\RG}h(g)\delta_{\RB}^{\frac{1}{4}}(t)\int_{\RN}f^{\vee}(g^{-1}({^t n}) t n ({^tg^{-1}}))\ud n\ud g\\
\end{align*}
Using the Iwasawa decomposition that $g=a {^tn}k$ with $a\in\RT(\RF)$, $n\in\RN(\RF)$ and $k\in\RK$, we have
\begin{align*}
    &\delta_{\RB}^{\frac{1}{4}}(t)\int_{\RN(\RF)}f^{\vee}(g^{-1}({^t n}) t n ({^tg^{-1}}))\ud n\\
    &= \delta_{\RB}^{\frac{1}{4}}(t)\int_{\RN(\RF)} f^{\vee}( a^{-1}  ({^t n}) t n a^{-1}   )\ud n\\
    &=\delta_{\RB}^{-\frac{1}{2}}(a)\CT(f^{\vee})(a^{-2}t).
\end{align*}
Then we have
\begin{align*}
    \CT((h\star f)^{\vee})(t)&=\int_{\RT(\RF)\times \RN(\RF)} h(a{^tn})\delta_{\RB}^{-\frac{1}{2}}(a)\CT(f^{\vee})(a^{-2}t)\ud^{\times} a \ud n\\
    &=\int_{\RT(\RF)}\delta_{\RB}^{\frac{1}{2}}(a) \int_{\RN(\RF)}h(an)\ud n \cdot  \CT(f^{\vee})(a^{-2}t)\ud ^{\times }a .
\end{align*}
Then for any unramified character $\chi$ of $\RT(\RF)$ such that $\chi \left( ((\Fo_{\RF}^{\times})^2)^n \right)  =1$, we have
\begin{align*}
    &\CM_{\chi}(h\star f)(y)\\
    &=(1-q^{-1})^n\int_{\RT(\RF)}\int_{\RT(\RF)}\delta_{\RB}^{\frac{1}{2}}(a) \int_{\RN(\RF)}h(an)\ud n \cdot  \CT(f^{\vee})(a^{-2}t)\ud ^{\times }a\cdot \chi(t)\prod_{i=1}^n y_i^{\val t_i}\ud ^{\times}t\\
    &=\int_{\RT(\RF)}\delta_{\RB}^{\frac{1}{2}}(a) \int_{\RN(\RF)}h(an)\ud n\prod_{i=1}^n y_i^{2\val a_i}\ud ^{\times}a \cdot (1-q^{-1})^n\int_{\RT(\RF)}\CT(f^{\vee})(t)\chi(t)\prod_{i=1}^n y_i^{\val t_i}\ud ^{\times}t \\
    &=\Sat(h)(y_1^2,\cdots,y_n^2)\CM_{\chi}(f)(y).
\end{align*}
\end{proof}

\begin{exm}\label{ex_hir}
    Let us show how the computation in \cite{Hir88} matches our relative Satake transform in the case of $\RX=\RO_n\backslash\GL_n$. Let $\chi=(\chi_1,\cdots,\chi_n)$ be an unramified character of $\RT(\RF)$ satisfying $\chi \left( ((\Fo_{\RF}^{\times})^2)^n \right)  =1$, for $s=(s_1,\cdots,s_n)\in\BC^n$, \cite{Hir88} defined
    \[
    L(x;\chi;s):=\int_{\RK} \prod_{i=1}^n |d_i(k.x)|^{s_i}\chi_i(d_i(k.x))\ud k 
    \]
    and
    \[
    F_{\chi}(f):=\int_{\RX(\RF)}f(x)L(x^{-1};\chi;\zeta)\ud x,
    \]
    where $\zeta$ is related to $s$ by $\displaystyle{s_i=-\zeta_i+\zeta_{i+1}-\frac{1}{2}}$ for $1\leq i\leq n-1$ and $\displaystyle{s_i=-\zeta_n+\frac{n-1}{4}}$, for $f\in\CS(\RX)^{\RK}$. Here on $\RX(\RF)$, we take the local Tamawagawa measure
    \[
    \ud x:=|\det x|^{-\frac{n+1}{2}}\prod_{i\le j} \ud x_{ij},
    \]
    which is characterized by
    \[
    \int_{\RX(\Fo_{\RF})}\ud x=\frac{\#\RX(\kappa_{\RF})}{q^{\dim\RX}}.
    \]

Indeed, we have
\begin{align*}
     F_{\chi}(f)&=\int_{\RX(\RF)}f(x)L(x^{-1};\chi;\zeta)\ud x\\
     &=\int_{\RX(\RF)}f(x)\int_{\RK} \prod_{i=1}^n |d_i(k.x^{-1})|^{s_i}\chi_i(d_i(k.x^{-1}))\ud k  \\
     &=\int_{\RX(\RF)}f(x^{-1}) \int_{\RK}\prod_{i=1}^n|d_i(x)|^{s_i}\chi_i(d_i(x))\ud k\ud x\\
     &=\int_{\RX(\RF)}f(x^{-1})\prod_{i=1}^n|d_i(x)|^{s_i}\chi_i(d_i(x))\ud x.
\end{align*}
Let us integral over the open $\RB$-orbit $\RX^{\circ}$, where we can write $x={^tn}tn$ with $n\in\RN(\RF)$ and $t\in\RT(\RF)$, then
\[
\prod_{i=1}^n\chi_i(d_i(x))=\prod_{i=1}^n\chi_i(t_1\cdots t_i  )
\]
and
\[
\prod_{i=1}^n|d_i(x)|^{s_i}=\prod_{i=1}^n|t_i|^{s_i+\cdots +s_n}=\delta_{\RB}^{-\frac{1}{4}}(t)\prod_{i=1}^n y_i^{\val t_i},
\]
where $y_i=q^{\zeta_i}$. Finally it is easy to see that 
\[
\ud x=(1-q^{-1})^n\delta_{\RB}^{\frac{1}{2}}(t)\ud ^{\times}t\ud n,
\]
hence we have
\[
 F_{\chi}(f)=\CM_{\chi^{\prime}}(f)(y),
\]
where $\chi^{\prime}=(\chi^{\prime}_1,\cdots,\chi^{\prime}_n)$ satisfying 
\[
\chi_i^{\prime}=\chi_i\cdots\chi_n.
\]

\end{exm}

\section{The Unramified Plancherel Formula}\label{sec_pl}

In this section, we will prove the unramified Plancherel formula for $\RX=\RO_n\backslash\GL_n$, generalizing \cite[Theorem 4 in \S 2]{Hir89}.

  Let $\RY:=\{N\in\Mat_n(\BC)\mid N^2=0\}$. 
Note that $\displaystyle{\RY=\overline{\mathcal O}_{2^{\lfloor\frac{n}{2}\rfloor},1^{n-2\lfloor\frac{n}{2}\rfloor}}}$
is co-adjoint orbit closure, where 
$\mathcal O_{2^{\lfloor\frac{n}{2}\rfloor},1^{n-2\lfloor\frac{n}{2}\rfloor}}$ is the nilpotent orbit in $\mathfrak{gl}_n$
containing the Jordan block of size 
$(2^{\lfloor\frac{n}{2}\rfloor},1^{n-2\lfloor\frac{n}{2}\rfloor})$.

First recall the local $L$-value attached to $\RY$ defined in \cite{CV26}. 
\begin{dfn}
For any $z=\diag(z_1,\cdots,z_n)\in\RT^{\vee}(\BC)\subset\GL_n(\BC)$, which acts on $\RY$ by conjugation, define
  \[L(z,\RY,s):=\sum_{d=0}^{\infty}q^{-sd}\tr(z|_{\BC[\RY]_d}),
  \]
  where $\BC[\RY]_d$ consists of homogeneous polynomials of degree $d$ on $\RY$. Let $\RM^\vee:=\RY\times\RY$, and 
  \begin{equation}\label{L-vallue}
      L(z,\RM^\vee,s)=L(z,\RY,s)^2.
  \end{equation}
\end{dfn}

\begin{rmk}
    The defining series converges absolutely and locally uniformly whenever
\[
 \max_{i,j}\left|\frac{z_i}{z_j}\right|<q^{\Re(s)},
\]
and then by analytic continuation. In particular, for $z\in\BS^n$ the series converges absolutely
for $\Re(s)>0$.
\end{rmk}

The main theorem we are going to prove is that

\begin{thm}\label{thm_pl}
Let $\BL_{\RX}$ be the characteristic function of $\RX(\Fo_{\RF})$, then for any $h\in\CH(\GL_n,\RK)$,
\[
\langle h\star \BL_{\RX},\BL_{\RX}\rangle_{\CL^2(\RX)}=\int_{\BS^n} \Sat(h)(z) \frac{L(z,\RM^\vee,1)}{L(z,\Fg\Fl_n,1)}\ud\mu_{\GL_n}(z),
 \]
where $\ud \mu_{\GL_n}$ is the Plancherel measure
\[
\ud \mu_{\GL_n}(z)=\frac{\prod_{j=1}^{n}(1-q^{-j})}{n!(1-q^{-1})^{n}}\prod_{1\le i<j\le n}
\left|\frac{1-\frac{z_i}{z_j}}{1-q^{-1}\frac{z_i}{z_j}}\right|^{2} d^{\times}z,
\]
and here $\ud ^{\times}z$ is the probability Haar measure on $\BS^n.$
\end{thm}

\begin{proof}
    This is a combination of the following Proposition~\ref{prp_gppl}, Proposition~\ref{prp_satval}, Proposition~\ref{prp_dualL} and Proposition~\ref{prp_comparison}.
\end{proof}

\begin{rmk}
    According to Theorem~\ref{thm_pl}, we predict that $\RM^\vee$ is the  the Hamiltonian dual variety of $\RT^*(\RO_n\backslash\GL_n)$. Note that $\RO_n\backslash\GL_n$ is not hyperspherical and is hence excluded in the framework of \cite{BZSV24}.
\end{rmk}
\begin{exm}
    Before moving to the general case, let us first look at the case that $n=2$ computed by Y. Hironaka~\cite{Hir89}.

   Let $\RG=\GL_2$, $\RK=\GL_2(\Fo_{\RF})$ and $\epsilon:=\chi(-1)$. For $(\zeta_1,\zeta_2)\in\BC^2$, recall that $s_1=-\zeta_1+\zeta_2-\frac{1}{2}$ and $\zeta_2=-\zeta_2+\frac{1}{4}$ in \cite{Hir88, Hir89}. \cite{Hir89} introduced the normalization
   \[
   \Psi(x;\chi;\zeta):=(q^{\zeta_2}-q^{\zeta_1-\frac{1}{2}})L(x;\chi;\zeta)
   \]
   and used the following normalized relative Satake transform, 
   \[
   \CF_{\chi}(f)(\zeta):=\frac{2(1-\epsilon q^{-1})}{(1-q^{-1})(1-q^{-2})}\int_{\RX(\RF)}f(x) \Psi(x^{-1};\chi;\zeta)\ud x.
   \]
Let $y_i=q^{\zeta_i}$, and $\ud y$ be the multiplicative Haar measure for $(y_1,y_2)\in\BS^1\times\BS^1$ with total volume $1$, and
\[
\ud \mu(y):=\frac{(1+q^{-1})^2}{4(1-\epsilon q^{-1})}\left|  \frac{1-\left(\frac{y_1}{y_2}\right)^2}{\left(1-q^{-1}\left(\frac{y_1}{y_2}\right)^2 \right) \left(1-q^{-\frac{1}{2}}\left(\frac{y_1}{y_2}\right)\right)}    \right|^2\ud^{\times} y,
\]
then \cite[Theorem 2 in \S 4]{Hir89} tells that
\[
\frac{2(1-\epsilon q^{-1})}{(1-q^{-1})(1-q^{-2})}\int_{\RX(\RF)}f_1(x)\overline{f_2}(x)\ud x=\sum_{\chi}\int_{\BS^1\times\BS^1}\CF_{\chi}f_1(\zeta)\overline{\CF_{\chi}f_2(\zeta)}\ud \mu(y).
\]

Now let us apply this formula to the case that $f_1=h\star \BL_{\RX}$ and $f_2=\BL_{\RX}$, where $f\in\CH(\RG(\RF),\RK)$ and $\BL_{\RX}$ is the characteristic function of $\RX(\Fo_{\RF})$. Because $\CF_{\chi}$ respects the Satake transform of $\GL_2$ (\cite[Lemma (1.11)]{Hir88}), we have
\[
\langle h\star \BL_{\RX},\BL_{\RX}\rangle _{\CL^2(\RX)}=\int_{\BS^1\times\BS^1}\Sat(h)(y_1^2,y_2^2)\left(   \sum_{\chi}\left|\CF_{\chi}\BL_{\RX}(\zeta)\right|^2      \right)\ud\mu(y).
\]
Write $\chi^*$ for the unique non-trivial unramified quadratic character of $\RF^{\times}$, then from the computation of Y. Hironaka, we have
\[
(\CF_{(1,1)}\BL_{\RX},\CF_{(1,\chi^*)}\BL_{\RX},\CF_{(\chi^*,1)}\BL_{\RX},\CF_{(\chi^*,\chi^*)}\BL_{\RX})=\frac{2(1-\epsilon q^{-1})}{1+q^{-1}}\left( y_2,\epsilon q^{-\frac{1}{2}}y_1,0,0  \right).
\]
Moreover, it is easy to compute the push-forward measure under $(y_1,y_2)\mapsto (z_1=y_1^2,z_2=y_2^2)$ of $\ud \mu(y)$ is 
\[
\frac{(1+q^{-1})^3   \left|1-\frac{z_1}{z_2}  \right|^2        }{4(1-\epsilon q^{-1})     \left|1-q^{-1}  \frac{z_1}{z_2}   \right|^4     }\ud^{\times} z,
\]
where $\ud ^{\times}z$ is the multiplicative Haar measure on $\BS^1\times\BS^1$ with total measure $1$. Therefore, we have
\[
\langle h\star \BL_{\RX},\BL_{\RX}\rangle_{\CL^2(\RX)}=\int_{\BS^1\times\BS^1} \Sat(h)(z_1,z_2) \frac{(1-q^{-2})^2}{\left|1-q^{-1}\frac{z_1}{z_2}\right|^2}   \underbrace{\frac{1+q^{-1}}{2}\frac{ \left|1-\frac{z_1}{z_2}  \right|^2   }{ \left|1-q^{-1}  \frac{z_1}{z_2}   \right|^2 }\ud ^{\times}z}_{\mathrm{Plancherel}\;\mathrm{measure}\;\mathrm{on}\;\mathrm{GL_2}}.
 \]

In the case $n=2$, one can compute easily that 
\[
L(z,\RY,1)=\frac{1-q^{-2}}{(1-q^{-1})\left(1-q^{-1}\frac{z_1}{z_2}\right)\left(1-q^{-1}\frac{z_2}{z_1}\right)},
\]
hence the above formula becomes
\[
(h\star \BL_{\RX},\BL_{\RX})=\int_{\BS^1\times\BS^1} \Sat(h)(z_1,z_2) \frac{L(z,\RY,1)^2}{L(z,\Fg\Fl_2,1)}\ud\mu_{\GL_2}(z),
 \]
where $\ud\mu_{\GL_2}(z)$ is the Plancherel measure on $\GL_2$.

\end{exm}

Now let us turn to the proof of Theorem~\ref{thm_pl}. For any $f\in\CC_c^{\infty}(\RX)$, let
\[
\omega_f(g):=\langle g.f,f\rangle_{\CL^2(\RX)} =\int_{\RX(\RF)}f({^tg}xg )f(x)\ud x,\; g\in\GL_n(\RF).
\]
Just as in the case $n=2$, we begin with the following proposition.

\begin{prp}\label{prp_gppl}

	\begin{align*}
	\langle h\star\BL_{\RX},\BL_{\RX}\rangle_{\CL^2(\RX)}=\int_{\BS^n}\Sat(h)(z_1,\cdots,z_n)\Sat(\omega_{\BL_{\RX}})(z_1,\cdots,z_n)\ud \mu_{\GL_n}(z),\end{align*}
    where\begin{align*}
   &Sat(\omega_{\BL_{\RX}})(z_1,\cdots,z_n)\\
  &=   \left( \sum_{\lambda\in\BZ^n} \left(\prod_{i=1}^n z_i^{\lambda_i}\right)  \left(\prod_{1\leq i<j\leq n}q^{-(\lambda_i-\lambda_j)}\right)^{\frac{1}{2}}\int_{\RN} \omega_{\BL_{\RX}}(\diag(\varpi^{\lambda_1},\cdots,\varpi^{\lambda_n})n)\ud n \right) 
	\end{align*}
   for $(z_1,\cdots,z_n)\in\BS^n$.
\end{prp}

\begin{proof}
    
A first observation is that 
\begin{align*}
    \langle h\star\BL_{\RX},\BL_{\RX}\rangle _{\CL^2(\RX)}&=\int_{\RX(\RF)}\int_{\RG(\RF)}h(g)\BL_{\RX}({^tg}xg)\ud g \overline{\BL_{\RX}}(x)\ud x\\
    &=\int_{\RG(\RF)} h(g)\omega_{\BL_{\RX}}(g)\ud g.
\end{align*}
Note that $\omega_{\BL_{\RX}}$ is a Harish-Chandra Schwartz function, then according to the Plancherel formula in \cite{Wal03},
    \[
    \langle h\star\BL_{\RX},\BL_{\RX}\rangle_{\CL^2(\RX)}=\int_{\BS^n}\Sat(h)(z_1,\cdots,z_n)\Sat(\omega_{\BL_{\RX}})(z_1,\cdots,z_n)\ud \mu_{\GL_n}(z),
    \]
    By Example~\ref{ex_sat} and the estamite in \cite[\S III.6]{Wal03}, we have
\begin{align*}
    \Sat(\omega_{\BL_{\RX}})(z_1,\cdots,z_n)=\sum_{\lambda\in\BZ^n} \left(\prod_{i=1}^n z_i^{\lambda_i}\right)  \left(\prod_{1\leq i<j\leq n}q^{-(\lambda_i-\lambda_j)}\right)^{\frac{1}{2}}\int_{\RN} \omega_{\BL_{\RX}}(\diag(\varpi^{\lambda_1},\cdots,\varpi^{\lambda_n})n)\ud n.
\end{align*}
\end{proof}

\begin{rmk}
    One can show actually that
    \begin{align*}
	& \sum_{\lambda\in\BZ^n} \left(\prod_{i=1}^n z_i^{\lambda_i}\right)  \left(\prod_{1\leq i<j\leq n}q^{-(\lambda_i-\lambda_j)}\right)^{\frac{1}{2}}\int_{\RN}\omega_{\BL_{\RX}}(\diag(\varpi^{\lambda_1},\cdots,\varpi^{\lambda_n}))n\ud n\\
    &=\frac{1}{2^n(1-q^{-1})^n} \sum_{\chi}\sum_{y^2=z} |\CM_{\chi}(\BL_{\RX})(y)|^2.
	\end{align*}
\end{rmk}

By \cite[Chapter 5, \S 3, (3.3)]{Mac95} we know that for dominant $\lambda$,

\[
\Sat(1_{\RK \diag(\varpi^{\lambda_1},\cdots,\varpi^{\lambda_n})\RK } )(z)=q^{\langle \rho,\lambda\rangle}\RP_{\lambda}(z),
\]
where 
\[
\RP_{\lambda}(z)=\prod_{j\in\BZ} \prod_{k=1}^{\#\{i\mid \lambda_i=j\}}\frac{1-q^{-1}}{1-q^{-k}}\sum_{w\in\FS_n}w\left( z^{\lambda}\prod_{i<j}\frac{1-q^{-1}\frac{z_j}{z_i}   }{1-\frac{z_j}{z_i}}        \right)
\]
is the Hall-Littlewood polynomial defined in \cite[Chapter 3, \S 2]{Mac95}. Therefore,
	\begin{align*}
		&\sum_{\lambda\in\BZ^n} \left(\prod_{i=1}^n z_i^{\lambda_i}\right)  \left(\prod_{1\leq i<j\leq n}q^{-(\lambda_i-\lambda_j)}\right)^{\frac{1}{2}}\int_{\RN} \omega_{\BL_{\RX}}(\diag(\varpi^{\lambda_1},\cdots,\varpi^{\lambda_n})n)\ud n \\
		&=\sum_{\lambda\;\mathrm{dominant}}q^{\langle \rho,\lambda\rangle} \omega_{\BL_{\RX}}(\diag(\varpi^{\lambda_1},\cdots,\varpi^{\lambda_n}))\RP_{\lambda}(z).
	\end{align*}

To compute the value $\omega_{\BL_{\RX}}$ on the maximal torus, we have the following lemma. 
\begin{lem}\label{lem_1}
If $\omega_{\BL_{\RX}}(\diag(\varpi^{\lambda_1},\cdots,\varpi^{\lambda_n})\neq 0$, then $\lambda_i=-\lambda_{n+1-i}$ for each $1\leq i\leq n$. In particular,
$\#\{i\mid \lambda_i>0\}=\#\{i\mid \lambda_i<0\}$. Moreover,
	\begin{align*}
		&\omega_{\BL_{\RX}}(\diag(\varpi^{\lambda_1},\cdots,\varpi^{\lambda_n}) )\\
		&=\frac{\prod_{i=1}^n (1-q^{-i}) }{\vol (\RK\diag(\varpi^{\lambda_1},\cdots,\varpi^{\lambda_n}) \RK )}\sum_{[Q]}\frac{ \vol(\RO(Q)(\RF)\cap \RK (\diag(\varpi^{\lambda_1},\cdots,\varpi^{\lambda_n})\RK   )   }{  q^{-\frac{n(n-1)}{2}} \#(\RO(Q)(\kappa_{\RF})) },
	\end{align*}
	where $Q$ runs over the representatives of the two $\RK$-orbits of symmetric matrices of size $n$ over $\Fo_{\RF}$ with determinant in $\Fo_{\RF}^{\times}$, the Haar measures are normalized such that $\vol(\RK)=1$ for $\RG$ and $\vol(\RO(Q)(\RF)\cap \RK)=1$ for $\RO(Q)(\RF)$, and $\kappa_{\RF}$ is the residue field of $\RF$.
\end{lem}

\begin{proof}
According to the definition of $\omega_{\BL_{\RX}}$, $\omega_{\BL_{\RX}}(\diag(\varpi^{\lambda_1},\cdots,\varpi^{\lambda_n}))\neq 0$ implies that there is some $x\in\GL_n(\Fo_{\RF})$ such that $y:={^tx}\diag(\varpi^{\lambda_1},\cdots,\varpi^{\lambda_n}) x\in\GL_n(\Fo_{\RF})$. Hence
\begin{align*}
\diag(\varpi^{-\lambda_n},\cdots,\varpi^{\lambda_1})={^t\diag(\varpi^{\lambda_1},\cdots,\varpi^{\lambda_n})^{-1}}&=x \diag(\varpi^{\lambda_1},\cdots,\varpi^{\lambda_n})y^{-1}\\
&\in\GL_n(\Fo_{\RF})\diag(\varpi^{\lambda_1},\cdots,\varpi^{\lambda_n})\GL_n(\Fo_{\RF}).
\end{align*}
Therefore, $\lambda_i=-\lambda_{n+1-i}$ for each $1\leq i\leq n$.

    As $\omega_{\BL_{\RX}}$ is invariant under $\RK$, averaging over $(\RK\diag(\varpi^{\lambda_1},\cdots,\varpi^{\lambda_n}) \RK )$ gives
    \begin{align*}
   & \vol (\RK\diag(\varpi^{\lambda_1},\cdots,\varpi^{\lambda_n}) \RK )\omega_{\BL_{\RX}}(\diag(\varpi^{\lambda_1},\cdots,\varpi^{\lambda_n}) )\\
    &=\int_{\RK\diag(\varpi^{\lambda_1},\cdots,\varpi^{\lambda_n}) \RK} \int_{\RX}\BL_{\RX}(xg)\BL_{\RX}(x)\ud x\ud g\\
    &=\sum_{[Q]}\vol (\RK.Q)\vol(\RK\diag(\varpi^{\lambda_1},\cdots,\varpi^{\lambda_n}) \RK \cap \RO(Q)(\RF)\RK),
    \end{align*}
    where $Q$ runs over the representatives of the two $\RK$-orbits of symmetric matrices of size $n$ over $\Fo_{\RF}$ with determinant in $\Fo_{\RF}^{\times}$. According to \cite[Lemma 2.3]{Hir88}, we see that
    \[
    \vol(\RK.Q)=\frac{\prod_{i=1}^n(1-q^{-i})}{q^{-\frac{n(n-1)}{2}} \#(\RO(Q)(\kappa_{\RF})) }.
    \]
   Note that
    \[
\vol(\RK\diag(\varpi^{\lambda_1},\cdots,\varpi^{\lambda_n}) \RK \cap \RO(Q)(\RF)\RK)=\vol(\RO(Q)(\RF)\cap \RK (\diag(\varpi^{\lambda_1},\cdots,\varpi^{\lambda_n})\RK   ) ,
    \]
    then we have the desired result.
\end{proof}

Recall that we have the following counting result over finite fields.
\begin{lem}\label{lem_counting}
	\begin{enumerate}
		\item When $n$ is odd,
		\[
		 q^{-\frac{n(n-1)}{2}} \#(\RO(Q)(\kappa_{\RF})) =2\prod_{i=1}^{\frac{n-1}{2}}(1-q^{-2i}).
		\]
		\item When $n$ is even,
		\[
		 q^{-\frac{n(n-1)}{2}} \#(\RO(Q)(\kappa_{\RF}))=2(1-\chi(\disc( Q))q^{-\frac{n}{2}})\prod_{i=1}^{\frac{n}{2}-1}(1-q^{-2i}),
		\]
		here $\chi$ is the unique non-trivial character $\kappa_{\RF}^{\times}/(\kappa_{\RF}^{\times})^2$.
	\end{enumerate}
\end{lem}

\begin{proof}
    See \cite[Chapter 11]{Tay92}.
\end{proof}

As for the volume part, we have
\begin{lem}\label{lem_vol}

\begin{enumerate}
		\item \[
		\vol (\RK\diag(\varpi^{\lambda_1},\cdots,\varpi^{\lambda_n}) \RK )=q^{2\langle\rho,\lambda\rangle}\frac{\prod_{i=1}^n(1-q^{-i})}{  \prod_{i=1}^{\#\{k\mid \lambda_k=0\} } (1-q^{-i})     \left( \prod_{j>0} \prod_{i=1}^{ \#\{ k \mid \lambda_k=j\}  }(1-q^{-i}) \right)^2  } .
		\]
		\item \begin{align*}
	&\vol(\RO(Q)(\RF)\cap (\RK \diag(\varpi^{\lambda_1},\cdots,\varpi^{\lambda_n})\RK)\\
	&=q^{\langle\rho,\lambda\rangle-\sum_{\lambda_i>0}\lambda_i}  \frac{ q^{-\frac{n(n-1)}{2}} \#(\RO(Q)(\kappa_{\RF})) }{  q^{-\frac{n_0(n_0-1)}{2}} \#(\RO(Q_0)(\kappa_{\RF}))     \left( \prod_{j>0} \prod_{i=1}^{ \#\{ k \mid \lambda_k=j\}  }(1-q^{-i}) \right)} ,
	    \end{align*}
	    where $n_0=\#\{k\mid \lambda_k=0\} $, and $Q_0$ is the quadratic form over $\kappa_{\RF}$ with dimension $n_0$ and $\disc(Q_0)\equiv \disc(Q)\in\kappa_{\RF}/\kappa_{\RF}^{\times}$.
	\end{enumerate}
\end{lem}

\begin{proof}
    $(1)$ is \cite[Chapter 5, \S 2]{Mac95} and $(2)$ is directly from \cite[Proposition 3.2.15]{Mac71}.
\end{proof}

Combine Lemma~\ref{lem_1}, Lemma~\ref{lem_counting} and Lemma~\ref{lem_vol} together, we have
\begin{prp}\label{prp_satval}
	\begin{align*}
	&  \Sat(\omega_{\BL_{\RX}})(z_1,\cdots,z_n) \\
	&=\sum_{\substack{\lambda\;\mathrm{dominant}, \\ \lambda_i = -\lambda_{n+1-i}\; \forall 1\leq i\leq n} }q^{-\sum_{\lambda_i>0}\lambda_i}\prod_{i=1}^{ \lceil\frac{ n-2\#\{ i\mid \lambda_i>0\}}{2} \rceil}\left(1-q^{-(2i-1)}\right)\left( \prod_{j>0}  \prod_{i=1}^{ \#\{i\mid \lambda_i=j  \} }(1-q^{-i})          \right)P_{\lambda}(z).
\end{align*}
\end{prp}

Now let us turn to the computation of $L(z,\RM^\vee,s)$. 
To this end,  we will use a symplectic resolution of $\RY$.
Let $V$ be the vector space of dimension $n$. Consider the Grassmannian $\Gr\left(\lfloor\frac{n}{2}\rfloor,n\right)$. Then the cotangent space at the point
\[
\{W\subset V\}\in \Gr\left(\lfloor\frac{n}{2}\rfloor,n\right)
\]
can be identified with $\Hom(V/W,W)$, which is the same as
\[
\{T\in\Hom(V,V)\mid \Im (T)\subset W\subset \ker T\},
\]
and we have the moment map
\[
\mu:\RT^*\Gr\left(\lfloor\frac{n}{2}\rfloor,n\right) =\{ (W\subset V,T:V\mapsto V)\mid \Im (T)\subset W\subset \ker T \}    \rightarrow\RY\subset\Fg\Fl_n:(W,T)\mapsto T.
\]
According to
\cite{KP79} and \cite{Fu03} the
 variety $Y$ is normal and $\mu:\RT^*\Gr\left(\lfloor\frac{n}{2}\rfloor,n\right)\rightarrow\RY$ is a symplectic resolution in the sense of A. Beauville \cite{Bea00}. That is, the Kirillov-Kostant form on the dense orbit pulls back to the canonical cotangent symplectic form.

\begin{prp}\label{prp_dualL}
We have the following two expressions of $L(z,\RY,1)$ that will be used later.
	\begin{enumerate}
		\item 	\[
	L(z,\RY,1)=\sum_{I\subset\{1,\cdots,n\} , \;\#I= \lfloor\frac{n}{2}\rfloor   }\prod_{i\in I,j\notin I}\frac{1}{\left(1-\frac{z_j}{z_i} \right)    \left( 1-q^{-1}\frac{z_i}{z_j}    \right) }.
	\]

			\item\[ 
			L(z,\RY,1)=\sum_{\ell(\alpha)\leq\lfloor\frac{n}{2}\rfloor  }q^{-|\alpha|}\chi_{\lambda(\alpha)}(z),
			\]
			where for $\alpha=(\alpha_1,\cdots,\alpha_{\ell(\alpha)})$ with $\alpha_1\geq \cdots\geq \alpha_{\ell(\alpha)}\geq 0$, $\displaystyle{|\alpha|:=\sum_{i=1}^{\ell(\alpha)}\alpha_i}$, 
			\[
			\lambda(\alpha):=(\alpha_1,\cdots,\alpha_{\ell}(\alpha),0,\cdots,0,-\alpha_{\ell(\alpha)},\cdots,-\alpha_1)
			\]
			and $\chi_{\lambda(\alpha)}$ is the Schur character.
			\end{enumerate}
\end{prp}

\begin{proof}
	Since $\RY$ is normal,
	according to Stack Project, Lemma 37.53.6, the moment map $\mu:\RT^*\Gr\left(\lfloor\frac{n}{2}\rfloor,n\right)\to Y$ indcues
\[\BC[\RY]=\BC[\RT^*\Gr\left(\lfloor\frac{n}{2}\rfloor,n\right)],\] and hence 
	\[
	\BC[\RY]_d=\RH^0\left(  \Gr\left(\lfloor\frac{n}{2}\rfloor,n\right),\Sym^d\left(\RT \Gr\left(\lfloor\frac{n}{2}\rfloor,n\right) \right) \right).
	\]
	Consider the action of $z\in \BS^n$ on $\Gr\left(\lfloor\frac{n}{2}\rfloor,n\right)$, then the Lefschetz fixed point formula \cite[Theorem 4.12]{AB68} tells us when $z_i\neq z_j$ for each $1\leq i,j\leq n$,
	\[
	L(z,\RY,1)=\sum_{d\geq 0}q^{-d}\sum_{p\in\Gr\left(\lfloor\frac{n}{2}\rfloor,n\right)^{\RT} }\frac{\tr\left(z|_{  \Sym^d \RT_p \Gr\left(\lfloor\frac{n}{2}\rfloor,n\right)   }\right)}{ \prod_{\chi\in\mathrm{wt}\left(\RT_p\Gr\left(\lfloor\frac{n}{2}\rfloor,n\right)       \right) }\left(1-\chi(z)^{-1}\right)      } .
	\]
	Fix a basis $\{e_1,\cdots,e_n\}$ of $V\cong\RF^n$, then 
	\[
	\Gr\left(\lfloor\frac{n}{2}\rfloor,n\right)^{\RT}=\left\{p_I:= \{\langle e_i\mid i\in I\rangle \subset V\} \mid I\subset\{1,\cdots,n\},\;\#I= \lfloor\frac{n}{2}\rfloor   \right\}.
	\]
	For each $p_I$,
	\[
	\RT_{p_I} \Gr\left(\lfloor\frac{n}{2}\rfloor,n\right) = \Hom\left(  \bigoplus_{j\notin I}\BC e_j,\bigoplus_{i\in I}\BC e_i    \right),
	\]
	hence
	\[
	\prod_{\chi\in\mathrm{wt}\left(\RT_p\Gr\left(\lfloor\frac{n}{2}\rfloor,n\right)       \right) }\left(1-\chi(z)^{-1}\right)   =\prod_{i\in I,j\notin I}\left( 1-\frac{z_j}{z_i} \right),
	\]
	and
	\[
	\sum_{d\geq 0}q^{-d}\tr\left(z|_{  \Sym^d \RT_p \Gr\left(\lfloor\frac{n}{2}\rfloor,n\right)   }\right)=\prod_{i\in I,j\notin I}\frac{1}{1-q^{-1}\frac{z_i}{z_j}},
	\]
	hence,
	\[
	L(z,\RY,1)=\sum_{I\subset\{1,\cdots,n\} , \;\#I= \lfloor\frac{n}{2}\rfloor   }\prod_{i\in I,j\notin I}\frac{1}{\left(1-\frac{z_j}{z_i} \right)    \left( 1-q^{-1}\frac{z_i}{z_j}    \right) }.
	\]
	
	Let $\RE_1$ be the vector bundle over $\Gr\left(\lfloor\frac{n}{2}\rfloor,n\right)$ whose fiber at $\{W\subset V\}$ is the vector space $V$ and $\RE_2$ the vector bundle whose fiber is $V/W$, then 
	\[
	\RT\Gr\left(\lfloor\frac{n}{2}\rfloor,n\right)=\RE_1^{\vee}\otimes\RE_2,
	\]
	hence the decomposition
	\[
	\Sym^d\RT\Gr\left(\lfloor\frac{n}{2}\rfloor,n\right)=\bigoplus_{\alpha}\BS_{\alpha}\RE_1^{\vee}\otimes\BS_{\alpha}\RE_2,
	\]
where $\alpha$ runs over all partitions of $d$ with length (the number of rows in the Young diagram) bunded by $\lfloor\frac{n}{2}\rfloor$, and $\BS_{\alpha}$ is the Schur functor, gives $(2)$.
	
\end{proof}

\begin{prp}\label{prp_comparison}
	We have
	\begin{align*}
		&\sum_{\substack{\lambda\;\mathrm{dominant} \\ \lambda_i = -\lambda_{n+1-i}\; \forall 1\leq i\leq n} }q^{-\sum_{\lambda_i>0}\lambda_i}\prod_{i=1}^{ \left\lceil\frac{n-2\#\{ i\mid \lambda_i>0\}}{2}\right\rceil}\left(1-q^{-(2i-1)}\right)\left( \prod_{j>0}  \prod_{i=1}^{ \#\{i\mid \lambda_i=j  \} }(1-q^{-i})          \right)P_{\lambda}(z)\\
		&=\left(\sum_{I\subset\{1,\cdots,n\} , \;\#I= \lfloor\frac{n}{2}\rfloor   }\prod_{i\in I,j\notin I}\frac{1}{\left(1-\frac{z_j}{z_i} \right)    \left( 1-q^{-1}\frac{z_i}{z_j}    \right) }\right)^2\prod_{1\leq i,j\leq n}\left(1-q^{-1}\frac{z_i}{z_j}\right),
	\end{align*}
where 
\[
\RP_{\lambda}(z)=\prod_{j\in\BZ} \prod_{k=1}^{\#\{i\mid \lambda_i=j\}}\frac{1-q^{-1}}{1-q^{-k}}\sum_{w\in\FS_n}w\left( z^{\lambda}\prod_{i<j}\frac{1-q^{-1}\frac{z_j}{z_i}   }{1-\frac{z_j}{z_i}}        \right).
\]
\end{prp}

\begin{proof}
	According to \cite[Chapter 3, \S 2, (2.7)]{Mac95}, the functions $P_{\lambda}$ form a basis of the space of symmetric functions $\BC[z_1^{\pm},\cdots,z_n^{\pm}]^{\FS_n}$, so let us compute coefficients of the right-hand side in terms of this basis, which will prove Proposition~\ref{prp_comparison}.
	
		According to \cite[Chapter VI, \S 9]{Mac95}, $P_{\lambda}$ is an orthogonal basis under the inner product
		\[
		\langle f,g\rangle :=\frac{1}{n!}\int_{\BS^n}f(z)g(z^{-1})\prod_{i\neq j}\frac{1-\frac{z_i}{z_j}}{1-q^{-1}\frac{z_i}{z_j}}\ud^{\times}z,
		\]
	where $\ud^{\times}z$ is the probability Haar measure on $\BS^n$. Plugging in the definition of $P_{\lambda}$, it is clear that the coefficients of $P_{\lambda}$ of $\displaystyle{\frac{L(z,\RY,1)^2}{L(z,\Fg\Fl_n,1)}}$ is the constant term of 
	\[
	z^{-\lambda}\left(\sum_{I\subset\{1,\cdots,n\} , \;\#I= \lfloor\frac{n}{2}\rfloor   }\prod_{i\in I,j\notin I}\frac{1}{\left(1-\frac{z_j}{z_i} \right)    \left( 1-q^{-1}\frac{z_i}{z_j}    \right) }\right)^2\prod_{1\leq i,j\leq n}\left(1-q^{-1}\frac{z_i}{z_j}\right)\prod_{i<j}\frac{1-\frac{z_j}{z_i}}{1-q^{-1}\frac{z_j}{z_i}},
	\]
	which is the same as the the coefficients of $z^{\lambda}$ in \[
	F_n:=\left(\sum_{I\subset\{1,\cdots,n\} , \;\#I= \lfloor\frac{n}{2}\rfloor   }\prod_{i\in I,j\notin I}\frac{1}{\left(1-\frac{z_j}{z_i} \right)    \left( 1-q^{-1}\frac{z_i}{z_j}    \right) }\right)^2\prod_{1\leq i,j\leq n}\left(1-q^{-1}\frac{z_i}{z_j}\right)\prod_{i<j}\frac{1-\frac{z_j}{z_i}}{1-q^{-1}\frac{z_j}{z_i}}.
	\] First it is clear that $c_{n}(\lambda)= 0$ if $\displaystyle{\sum_{i=1}^n\lambda_i\neq 0}$. So we may assume $\displaystyle{\sum_{i=1}^n\lambda_i=0}$. If $\lambda\neq 0$, then $\lambda_1>0$. Let us first pick up the coefficient of $z_1^{\lambda_1}$. Let us view $F_n$ as a function of $z_1$ and assume $z_2,\cdots,z_n$ are distinct. For each $j>1$, 
	\[
	\prod_{i\in I,j\notin I}\frac{1}{\left(1-\frac{z_j}{z_i} \right)    \left( 1-q^{-1}\frac{z_i}{z_j}    \right) }
	\]
	has a pole at $z_1=qz_j$ if and only if $1\in I $ and $j\notin I$, then one can compute easily that
	\[
	\left(1-q^{-1}\frac{z_1}{z_j} \right)L(z,\RY,1)|_{z_1=q z_j}= \frac{ L(\widehat{z},\RY_{n-2},1) }{(1-q^{-1})\prod_{k\neq 1,j}  \left(1-\frac{z_j}{z_k}\right)\left(1-q^{-1} \frac{z_k}{z_j}\right)   } |_{z_1=qz_j} ,
	\]
	where $\widehat{z}$ is obtained from $z$ by deleting $z_1$ and $z_j$, and $\RY_{n-2}=\{N^2=0\mid N\in \Fg\Fl_{n-2}\}$. Therefore,
	\[
	\left(1-q^{-1}\frac{z_1}{z_j} \right)F_n|_{z_1=qz_j}= (1-q^{-1})F_{n-2}(\widehat{z})\prod_{k>j}\frac{q^{-1}-\frac{z_k}{z_j}}{1-q^{-1}\frac{z_k}{z_j}}.
	\] 
	By looking at the degree of $F_n$, it is bounded when $|z_1|\rightarrow\infty$, hence the coefficients of $z_1^{\lambda_1}$ is 
	\begin{align*}
		-\sum_{j=2}^n\Res_{z_1=qz_j}\frac{F_n}{z_1^{\lambda_1+1}}=-\sum_{j=2}^n
\lim_{z_1\rightarrow qz_j}	(z_1-qz_j)\frac{F_n}{z_1^{\lambda_1+1}}=\sum_{j=2}^n\left( \frac{1}{qz_j}  \right)^{\lambda_1}\lim_{z_1\rightarrow qz_j}\left(  1-q^{-1} \frac{z_1}{z_j} \right)F_n
\end{align*}
Note that the coefficients of $z_j^{\lambda_1+\lambda_j}$ in $\displaystyle{\prod_{k>j}\frac{q^{-1}-\frac{z_k}{z_j}}{1-q^{-1}\frac{z_k}{z_j}}}$ is non-zero only when $\lambda_j=-\lambda_1$, in which case the coefficient is $q^{j-n}$. We may assume $\lambda_1\geq -\lambda_n$ to start with because $c_n(\lambda_1,\cdots,\lambda_n)=c_n(-\lambda_n,\cdots,-\lambda_1)$. Then $c_n(\lambda)= 0$ unless $\lambda_n=-\lambda_1$ because $\lambda_1\geq\cdots\geq\lambda_n$. Due to the same reason, we must have
\[
\{j\mid \lambda_j=-\lambda_1\}=\{  n-\ell+1\leq  j\leq n    \}
\]	
for some $\ell$, hence
\[
c_n(\lambda)=(1-q^{-1})q^{-\lambda_1}\sum_{j=n-\ell+1}^{n}q^{j-n}c_{n-2}(\widehat{\lambda})=q^{-\lambda_1}(1-q^{-\ell})c_{n-2}(\widehat{\lambda}),
\]
where $\widehat{\lambda}$ is the one obtained from $\lambda$ by deleting $\lambda_1$ and $\lambda_n$. By inducetion, we get
\[
c_{n}(\lambda)=q^{-\sum_{\lambda_i>0}\lambda_i}\left( \prod_{j>0}  \prod_{i=1}^{ \#\{i\mid \lambda_i=j  \} }(1-q^{-i})          \right)c_{\#\{i\mid \lambda_i=0\}}(0).
\]
According to Proposition~\ref{prp_dualL} and the orthogonality of Schur characters, we have
\begin{align*}
	c_{\#\{i\mid \lambda_i=0\}}(0)&=\frac{\prod_{i=1}^{\#\{i\mid \lambda_i=0\}}(1-q^{-1})}{\#\{i\mid \lambda_i=0\}!}\int_{\BS^{ \#\{i\mid \lambda_i=0\}    }}\left(\sum_{\ell(\alpha)\leq\lfloor\frac{n}{2}\rfloor  }q^{-|\alpha|}\chi_{\lambda(\alpha)}(z)\right)^2  \prod_{i\neq j}\left(1-\frac{z_i}{z_j}\right)     \ud^{\times}z\\
&=\prod_{i=1}^{\#\{i\mid \lambda_i=0\}}(1-q^{-1})\sum_{\ell(\alpha)\leq \lfloor\frac{n}{2}\rfloor}|q|^{-2|\alpha|}=\prod_{i=1}^{ \left\lceil\frac{n-2\#\{ i\mid \lambda_i>0\}}{2}\right\rceil}\left(1-q^{-(2i-1)}\right),
\end{align*}
which finishes the proof.

\end{proof}

\bibliographystyle{alpha}
	\bibliography{references.bib}
\end{document}